\documentclass{theclass}
\usepackage[T1]{fontenc}
\usepackage[utf8]{inputenc}
\usepackage{microtype,needspace}

\theoremstyle{plain}

\DeclareMathOperator{\scat}{sc}
\DeclareMathOperator{\mpn}{mp}
\DeclareMathOperator{\smp}{smp}
\newcommand{\one}{\mathbf{1}}
\newcommand{\dx}{\partial}
\newcommand{\Pett}{\mathcal P}
\allowdisplaybreaks[1]
\makeatletter
\let\originalblfootnote\blfootnote
\renewcommand{\blfootnote}[1]{%
  \ifnum\@authorcount>0\relax\originalblfootnote{#1}\fi}
\makeatother

\begin{document}

\begin{frontmatter}
\titledata{Matching extensions and vertex cuts\\in strongly regular graphs}{}
\authordata{Federico Romaniello}
{Dipartimento per l'Innovazione Umanistica, Scientifica e Sociale\\ Universit\`{a} degli Studi della Basilicata, Potenza, Italy\\ }{federico.romaniello@unibas.it}{}

\begin{abstract}
Let $G$ be a graph of order $v$ and let $u,m$ be non-negative integers
such that $v-u$ is even and $u+2m\le v-2$. We say that $G$ is
$(u,m)$-extendable if, for every set $U$ of $u$ vertices, $G-U$
contains a matching of size $m$ and every such matching extends
to a perfect matching of $G-U$. We determine all pairs $(u,m)$
for which a strongly regular graph is $(u,m)$-extendable.
For a fixed admissible pair and a primitive strongly regular graph
containing triangles, the answer depends only on the valency and
the largest matching number of a local graph. In the triangle-free case,
the parameters of the graph suffice.
In particular, we determine the extendability of primitive strongly
regular graphs of even order and the near-extendability of those of
odd order. This settles a conjecture of Cioabă and Li.
We prove that every vertex cut leaving $c$ components in a primitive
strongly regular graph of valency $k$ has size at least $k+c-2$ and
characterise equality. Finally, we determine all minimum matching
preclusion sets and all minimum strong matching preclusion sets of
these graphs.
\end{abstract}
\end{frontmatter}

\section{Introduction}\label{sec:intro}

All graphs considered in this paper are finite, simple and undirected.
A \emph{matching} of a graph $G$ is a set of pairwise non-adjacent edges
of $G$. A matching is said to be \emph{perfect} if it covers every vertex
of $G$ and \emph{near-perfect} if it covers all but one vertex of $G$.
We write $V(M)$ for the set of vertices covered by $M$, $\nu(G)$ for
the matching number of $G$ and $\alpha(G)$ for its independence number.

A $k$-regular graph $G$ of order $v$, where $0<k<v-1$, is
\emph{strongly regular} with parameters $(v,k,\lambda,\mu)$ if any
two adjacent vertices have exactly $\lambda$ common neighbours and
any two distinct non-adjacent vertices have exactly $\mu$ common
neighbours. A strongly regular graph is said to be \emph{primitive}
if both $G$ and its complement $\overline G$ are connected.
For a vertex $x$ of $G$, we denote by $N(x)$ its neighbourhood and
by $N[x]$ the set $N(x)\cup\{x\}$. The graph induced by $N(x)$ is
called the \emph{local graph} at $x$.

We wish to determine how many edges of a perfect matching can be
prescribed in a strongly regular graph after deleting a given number
of vertices. To see the connection with vertex cuts, suppose that $G$
has even order and a matching $M$ does not extend to a perfect matching
of $G$. Applying Tutte's theorem~\cite{Tutte} to $G-V(M)$ and using
parity, we obtain a set $V(M)\subseteq S\subseteq V(G)$ such that
$G-S$ has at least $|S|-2|M|+2$ odd components.

Let $c(X)$ denote the number of components of a graph $X$ and let
$\Pett$ denote the Petersen graph. In 1985, Brouwer
and Mesner~\cite{BM} proved that every vertex cut of a connected
strongly regular graph of valency $k$ has cardinality at least $k$
and that the only vertex cuts of cardinality $k$ are the neighbourhoods
of its vertices. For primitive strongly regular graphs we obtain the
following refinement.

\begin{theorem}\label{th:cut}
Let $G$ be a primitive strongly regular graph of valency $k$.
If $S\subseteq V(G)$ and $c=c(G-S)\ge2$, then
\begin{equation}\label{eq:cut}
 |S|\ge k+c-2.
\end{equation}
Equality holds if and only if one of the following occurs.
\begin{enumerate}
\item $S=N(x)$ for some $x\in V(G)$, in which case $c=2$.
\item $G\cong\Pett$ and $G-S\cong 3K_2$, in which case $|S|=4$ and $c=3$.
\end{enumerate}
\end{theorem}

The proof uses the edge connectivity of the second subconstituent
$L_x=G-N[x]$. Indeed, if $x$ lies in one component of $G-S$, all
the other components lie in $L_x$.

The \emph{scattering number}, introduced by Jung~\cite{Jung}, is defined
for a connected non-complete graph $G$ by
\[
  \scat(G)=\max\{c(G-S)-|S|:S\subseteq V(G),\ c(G-S)\ge2\}.
\]
Considering a minimum vertex cut gives $\scat(G)\ge 2-\kappa(G)$,
where $\kappa(G)$ denotes the connectivity of $G$. Thus
Theorem~\ref{th:cut} gives $\scat(G)=2-k$ for every primitive strongly
regular graph of valency $k$. Except for the Petersen graph, the only
sets attaining the maximum are the neighbourhoods of the vertices.

Dankelmann, Goddard, McPillan and Swart~\cite{DGMS}
proved that $\scat(G)=2-\kappa(G)$ whenever $\kappa(G)\ge2$ and the
toughness of $G$ is $\kappa(G)/2$. Cioabă and Wong~\cite{CW} showed that this hypothesis holds
for square lattice graphs $L_2(n)=L(K_{n,n})$, $n\ge2$, and for
triangular graphs $T(n)=J(n,2)$, $n\ge5$. They also noted that the Petersen graph
has toughness $4/3$, attained by the cut in Theorem~\ref{th:cut}(ii).

We use Theorem~\ref{th:cut} to settle a conjecture of Cioabă and Li
on matching extension.

Let $G$ be a graph of order $v$ and let $m$ be a non-negative integer.
If $v$ is even and $2m\le v-2$, then $G$ is said to be
\emph{$m$-extendable} if it contains a matching of size $m$ and every
matching of size $m$ extends to a perfect matching of $G$.
We do not require $G$ to be connected.
If $v$ is odd and $2m\le v-3$, then $G$ is \emph{$m$-near-extendable}
if $G-z$ is $m$-extendable for every $z\in V(G)$. In particular, given
a matching $M$ of size $m$, the vertex missed by a near-perfect matching
containing $M$ can be prescribed arbitrarily in $V(G)\setminus V(M)$.
The largest such integer $m$, whenever it exists, is the
\emph{extendability} or the \emph{near-extendability} of $G$, denoted
by $\operatorname{ext}(G)$ or $\operatorname{nex}(G)$, respectively.

In 2014, Cioabă and Li determined the extendability and the
near-extendability of several families of strongly regular graphs.
They observed that every primitive triangle-free strongly regular
graph of even order then known has extendability $k-2$ and proved
that the $M_{22}$ graph has near-extendability $13$. They proposed
the following conjecture.

\begin{conjecture}[Cioabă and Li~{\cite{CL}}]\label{conj:CL}
Let $G$ be a primitive strongly regular graph of valency $k$ and let
$\ell=\lceil k/2\rceil-1$. If $G$ has even order, then $G$ is
$\ell$-extendable. If $G$ has odd order, then $G$ is
$\ell$-near-extendable.
\end{conjecture}

Cioabă and Li also announced, without proof, that a primitive strongly
regular graph is $4$-extendable if its order is even and $k\ge9$, and
$2$-near-extendable if its order is odd and $k\ge6$.
Koroman~\cite{Kor} proved the latter assertion.
Kutnar et al.~\cite{KMS} characterised $2$- and $3$-extendability
for connected co-edge-regular graphs of even order.

To determine $\operatorname{ext}(G)$ and $\operatorname{nex}(G)$
exactly, we consider the more general problem of Liu and
Yu~\cite{LiuYu,LiuYu2}.

A pair $(u,m)$ of non-negative integers is \emph{admissible} if $v-u$
is even and $u+2m\le v-2$. A graph $G$ of order $v$
is \emph{$(u,m)$-extendable} if $G-U$ is $m$-extendable for every set
$U\subseteq V(G)$ of cardinality $u$. Thus $(0,m)$-extendability and
$(1,m)$-extendability correspond to $m$-extendability and
$m$-near-extendability, respectively, whereas $(u,0)$-extendability
coincides with $u$-factor-criticality.

For $0\le u\le v-2$ with $v-u$ even, let
\[
 p_u(G)=\min\{|M|: |U|=u,\ M\text{ a matching in }G-U,\
             G-U-V(M)\text{ has no $1$-factor}\}.
\]
Here $U\subseteq V(G)$ and we allow $M=\varnothing$. A $1$-factor is
a perfect matching, including the empty matching for the graph of order
zero. We put $p_u(G)=+\infty$ if no such pair exists. Thus $p_u(G)=\min_{|U|=u}p_0(G-U)$.
A matching attaining the minimum leaves at least two vertices
uncovered in $G-U$, by parity and the convention above.

Cioabă and Li~\cite{CL} observed that a matching of $G-x$ covering
$N(x)$ cannot be extended to a perfect matching of $G$. An edge of
such a matching covers two neighbours of $x$ precisely when it belongs
to the local graph at $x$.

Our main result determines $p_u(G)$ in terms of the parameters of $G$
and, when $\lambda>0$, the largest matching number of a local graph.

\begin{theorem}\label{th:exact}
Let $G$ be a primitive strongly regular graph with parameters
$(v,k,\lambda,\mu)$ and let $b=\max_{x\in V(G)}\nu(G[N(x)])$.
For every admissible pair $(u,m)$, $G$ is $(u,m)$-extendable if and only if $m<p_u(G)$, where
\begin{equation}\label{eq:threshold}
p_u(G)=
\begin{cases}
 0 & u\ge k,\\
 \max\{\lceil(k-u)/2\rceil,\ k-u-b\} & u<k,\ \lambda>0,\\
 k-u-1 & u<\mu,\ \lambda=0,\\
 k-u & \mu\le u<k,\ \lambda=0 .
\end{cases}
\end{equation}
\end{theorem}

For the graphs in Theorem~\ref{th:exact}, $\operatorname{ext}(G)=p_0(G)-1$
if $v$ is even and $\operatorname{nex}(G)=p_1(G)-1$ if $v$ is odd.

\begin{corollary}\label{th:CL}
Let $G$ and $b$ be as in Theorem~\ref{th:exact}. If $v$ is even,
then
\[
 \operatorname{ext}(G)=
 \begin{cases}
 k-b-1 & \lambda>0,\\
 k-2 & \lambda=0.
 \end{cases}
\]
If $v$ is odd, then
\[
 \operatorname{nex}(G)=
 \begin{cases}
 \max\{k/2-1,k-b-2\}&\lambda>0,\\
 k-3&\lambda=0,\ G\not\cong C_5,\\
 0&G\cong C_5 .
 \end{cases}
\]
In particular, $\operatorname{ext}(G)\ge\lceil k/2\rceil-1$ for $v$
even and $\operatorname{nex}(G)\ge\lceil k/2\rceil-1$ for $v$ odd.
\end{corollary}

Corollary~\ref{th:CL}, proved in
Section~\hyperlink{proof:CL}{\ref*{sec:proofs}}, strengthens
Conjecture~\ref{conj:CL}.

An extension of Theorem~\ref{th:cut} to mixed cuts allows us to delete
edges as well as vertices. For $D\subseteq V(G)$ and $B\subseteq E(G-D)$,
write $G-D-B$ for the graph obtained by deleting the edges of $B$
from $G-D$.

\begin{theorem}\label{th:failure}
Let $G$ be a primitive strongly regular graph of valency $k$.
Let $D\subseteq V(G)$ and $B\subseteq E(G-D)$ with $|D|+|B|\le k$
and put $H=G-D-B$.
If $|V(H)|$ is odd, $H$ has a near-perfect matching.
If $|V(H)|$ is even, $H$ has no perfect matching if and only if
one of the following holds.
\begin{enumerate}
\item $H$ has an isolated vertex.
\item $G\cong\Pett$, $D=\varnothing$, and $B$ is an induced matching
of size three in $G$.
\end{enumerate}
Both exceptions in the even-order assertion require $|D|+|B|=k$.
\end{theorem}

Park and Ihm~\cite{PI} introduced the notion of \emph{strong matching
preclusion} and proved the corresponding result for the Petersen graph.
They attribute the case of edge deletions alone to Brigham et al., see also~\cite{CLL}. The three edges in
Theorem~\ref{th:failure}(ii) are precisely the edges of a subgraph
$G-S$ as in Theorem~\ref{th:cut}(ii). Wang, Feng and Zhang~\cite{WFZ}
considered cycles and $2$-dimensional $k$-ary cubes for odd $k$, which
include $C_5$ and $L_2(3)$, respectively.

We prove Theorem~\ref{th:cut} in Section~\ref{sec:vertex} and
deduce Conjecture~\ref{conj:CL} in Section~\ref{sec:tutte}.
Section~\ref{sec:extension} is devoted to the proofs of
Theorem~\ref{th:exact} and Corollary~\ref{th:CL}. In
Section~\ref{sec:conseq} we discuss some consequences and treat
the imprimitive graphs. The bound on mixed cuts in
Section~\ref{sec:mixed} yields Theorem~\ref{th:failure} in
Section~\ref{sec:applications}, where we also consider extensions
avoiding a prescribed matching. Section~\ref{sec:odd} deals with
matching preclusion for graphs of odd order. We conclude with
some remarks in Section~\ref{sec:scope}.

\section{Vertex cuts}\label{sec:vertex}

Unless explicitly stated otherwise, throughout the rest of the paper
$G$ is a primitive strongly regular graph with
parameters $(v,k,\lambda,\mu)$. We identify a component with its vertex
set when no confusion can arise. For a graph $L$ and a set
$U\subseteq V(L)$, let $\dx_L U$ denote the set of edges of $L$ with
exactly one endpoint in $U$. We write $\dx U$ for $\dx_G U$.

We first recall some properties of the eigenvalues of $G$.
Let $A$ be the adjacency matrix of $G$. Primitivity gives $0<\mu<k$.
Indeed, $\mu=0$ would make $G$ a union of cliques, while $\mu=k$ would
make it complete multipartite. From
\[
 A^2=(k-\mu)I+(\lambda-\mu)A+\mu J,
\]
where $J$ is the all-ones matrix, the eigenvalues are $k>r>0>-h$ with
\begin{equation}\label{eq:parameters}
 d:=k-\mu=rh,\qquad r-h=\lambda-\mu,\qquad
 v=k+1+\frac{(r+1)k(h-1)}{\mu}.
\end{equation}
Both restricted roots occur. Otherwise $A$ would have the form
$\theta I+(k-\theta)J/v$, impossible since $G$ has both edges and
non-edges. The identity $(A-rI)(A+hI)=\mu J$ applied to the all-ones vector
$\one$ gives $(k-r)(k+h)=\mu v$, whence the expression for $v$. An induced path on three vertices gives
$h>1$ by interlacing.

For a set $X$ of $n>0$ vertices, let $\one_X$ be its characteristic
vector and $\bar d$ the average degree of $G[X]$. Applying
the least eigenvalue bound to $\one_X-(n/v)\one$ gives
$n\bar d-kn^2/v\ge-h(n-n^2/v)$, so $\bar d\ge (k+h)n/v-h$.
In particular, if $\bar d\le r$, then
\[
 v-n\ge\frac{v(k-r)}{k+h}=\frac{(k-r)^2}{\mu}.
\]

The two restricted eigenvalues $r,-h$ are either integers or conjugate
quadratic irrationals of equal multiplicity. In the latter case the
trace of $A$ gives $h-r=2k/(v-1)$, an integer strictly between $0$
and $2$. Hence
\begin{equation}\label{eq:conf}
 h=r+1,\qquad d=\mu=r(r+1),\qquad k=2\mu,\qquad v=4\mu+1.
\end{equation}
In particular, $h<2$ implies $\mu=h(h-1)<2$, giving $G\cong C_5$.
For $C_5$ no cut leaves more than two components, and a cut of size
two consists of two non-adjacent vertices, the neighbours of a common
vertex. This proves Theorem~\ref{th:cut} in this case.
For the remainder of this section we may therefore assume that
$G\not\cong C_5$. In particular, $h\ge2$, $r\ge1$ and $d\ge2$.

Recall that $L_x=G-N[x]$ is induced by the vertices at distance
two from $x$. Its connectedness is known~\cite{CK}. To bound the
edge boundaries in~\eqref{eq:balance}, we need the following stronger
property. We adapt an argument of Cioabă~\cite{Cioaba}.

\begin{lemma}\label{lem:local}
For every $x$, the graph $L_x$ is $d$-regular and $d$-edge-connected.
\end{lemma}
\begin{proof}
Every vertex of $L_x$ has exactly $\mu$ neighbours in $N(x)$, giving
regularity. By interlacing its second largest adjacency eigenvalue is
at most $r=d/h\le d/2$. Suppose that $A_1,A_2$ partition $V(L_x)$
into two non-empty sets with $t<d$ edges between them. Put $a_i=|A_i|$.
Since $t\ge a_i(d-a_i+1)\ge d$ if $a_i\le d$, both sets have size at
least $d+1$. Applying the Laplacian Rayleigh quotient to
$a_1^{-1}\one_{A_1}-a_2^{-1}\one_{A_2}$, which is orthogonal to $\one$, gives
\[
 \frac d2 \le d-\lambda_2(L_x)
 \le t\left(\frac1{a_1}+\frac1{a_2}\right)
 \le \frac{2(d-1)}{d+1}<\frac d2 .
\]
This contradiction proves the assertion.
\end{proof}

We now fix the notation used in the proof of Theorem~\ref{th:cut}.
Let $S$ be a vertex cut, $s=|S|$, and $c=c(G-S)\ge3$. Choose a smallest
component $C$ of $G-S$, put $a=|C|$, and fix $x\in C$.
The other components $B_1,\ldots,B_{c-1}$ are contained in
$L=L_x$. Write $b_i=|B_i|$, and let $\bar d_i$ be the average degree
of $G[B_i]$. Put
\[
 Z=V(L)\setminus\bigcup_{i=1}^{c-1} B_i,
 \qquad |Z|=(v-k-1)-(v-s-a)=s-k+a-1.
\]
The set $Z$ may contain vertices of $C$ as well as vertices of $S$.
Every edge of $\dx_L B_i$ ends in $Z$. Since each $B_i$ is non-empty
and at least one other $B_j$ lies in $L$, Lemma~\ref{lem:local} gives
\begin{equation}\label{eq:balance}
 d|Z|=2|E(L[Z])|+\sum_{i=1}^{c-1}|\dx_L B_i|,
 \qquad |\dx_L B_i|=b_i(d-\bar d_i)\ge d.
\end{equation}
In particular, $|Z|\ge c-1$.

\begin{lemma}\label{lem:radius}
Let $G\not\cong C_5$ and let $S$ leave $c\ge3$ components, with $s=|S|$.
If $s\le k+c-2$, every component of $G-S$ has spectral radius at most $r$.
\end{lemma}
\begin{proof}
By~\eqref{eq:balance},
\begin{equation}\label{eq:sandwich}
 c-1\le |Z|\le a+c-3,
\end{equation}
so $a\ge2$. Suppose some component has spectral radius greater than $r$.
Every other component then has spectral radius strictly less than $r$.
Indeed, if a second component had spectral radius at least $r$, take
positive Perron vectors on the two components and extend them by zeros.
A non-zero linear combination orthogonal to $\one$ uses both vectors.
As there are no edges between their supports, its Rayleigh quotient
for $A$ is a weighted average of the two radii with both weights
positive. This contradicts $\lambda_2(G)=r$.

At least $c-2$ of the $B_i$ thus have $\bar d_i<r\le d/2$. Each of
these contributes more than $ad/2$ to the sum in~\eqref{eq:balance}.
Using the bound $d$ for the remaining term gives
\[
 a+c-3\ge |Z|>1+(c-2)a/2.
\]
Equivalently, $(c-4)(a-2)<0$. Thus $c=3$, $a>2$ and $s\le k+1$.

Choose vertices of internal degrees $u,w<r$, one in each of the two
components of spectral radius less than $r$. Such vertices exist since
the minimum degree is at most the spectral radius. Their $\mu$ common
neighbours all lie in $S$, so
\[
 k+1\ge s\ge (k-u)+(k-w)-\mu=k+d-u-w.
\]
Thus $d-1\le u+w<2r$. If $r$ is integral, then
$u+w\le2r-2\le d-2$. Otherwise $d=r(r+1)$ by~\eqref{eq:conf},
so $r<2$, $u,w\le1$ and $d\le3$. Yet each of the two components is
connected of order at least three, with average degree at least $4/3$.
Hence $r>4/3$ and $d=r(r+1)>3$, again a contradiction.
\end{proof}

We now use the preceding lemma to bound the number of edges from $Z$ to each $B_i$.

\begin{proof}[Proof of Theorem~\ref{th:cut}]
For $c=2$ the bound and the necessity of $S=N(x)$ in the equality
case follow from Brouwer and Mesner~\cite{BM}. Conversely, deleting
$N(x)$ leaves $x$ isolated and $L_x$ connected by Lemma~\ref{lem:local}.
Recall that $C_5$ was handled separately.

Assume $c\ge3$ and $s\le k+c-2$. Keep the notation of
\eqref{eq:balance}. Lemma~\ref{lem:radius} gives $\bar d_i\le r$
for all $i$. Since $a\ge2$ by~\eqref{eq:sandwich},
\begin{equation}\label{eq:tight}
 a+c-3\ge |Z|\ge (c-1)a(1-1/h)\ge (c-1)a/2\ge a+c-3,
\end{equation}
where the last inequality is equivalent to $(c-3)(a-2)\ge0$.
Equality holds throughout. Thus $s=k+c-2$, $h=2$ and
$b_i=a$, $\bar d_i=r$ for every $i$. In particular $a\ge r+1$,
since $\bar d_i\le b_i-1$.

By Lemma~\ref{lem:radius}, the average degree of $G-S$ is at most
$r$. The estimate at the beginning of this section gives
\[
 k+c-2=s\ge\frac{(k-r)^2}{\mu}=k+\frac{r^2}{\mu},
\]
since $k=\mu+2r$. On the other hand, by~\eqref{eq:parameters},
\[
 c(r+1)\le ca=v-s=\frac{(r+1)k}{\mu}+3-c
                    \le\frac{(r+1)k}{\mu}.
\]
Combining these bounds gives
\[
 2+\frac{r^2}{\mu}\le c\le \frac{k}{\mu}=1+\frac{2r}{\mu}.
\]
Hence $(r-1)^2+\mu\le1$. Since $\mu\ge1$, we obtain $r=\mu=1$,
whence $c=3$ and $a=2$.
The parameters are $(10,3,0,1)$, which determine the Petersen
graph. Indeed, the six vertices at distance two from any fixed vertex
induce a triangle-free $2$-regular graph, hence a $6$-cycle. The two
vertices on this cycle adjacent to the same neighbour of the fixed
vertex must be opposite, since triangles and $4$-cycles are excluded.
This determines all adjacencies.

Conversely, for any edge $uv$ of $\Pett$, its four external neighbours
form a set $S$ whose removal leaves $3K_2$. Each remaining vertex other
than $u,v$ has one common neighbour with $u$ and one with $v$, and
these are distinct vertices of $S$. Thus all six remaining vertices
have degree one. Every such cut attains~\eqref{eq:cut}.
\end{proof}

\begin{remark}\label{rem:quantitative}
For $c=3$ the inequality $|S|\ge k+1$ already follows from the
result of Brouwer and Mesner~\cite{BM} and the connectedness of $L_x$.
Theorem~\ref{th:cut} characterises the case of equality. If $c\ge4$,
then $|S|\ge k+c-1$. We can improve this bound in terms of the order
$a$ of a smallest component when $a\ge2$.
In this range
\[
 |S|\ge k+c-1+\left\lfloor\frac{(c-4)(a-2)}2\right\rfloor.
\]
For $a=2$ this follows from the equality classification. For $a>2$,
the argument of Lemma~\ref{lem:radius} gives, without any restriction on $s$,
\[
                 |Z|>1+(c-2)a(1-1/h).
\]
Indeed, if a component has spectral radius greater than $r$, at least
$c-2$ terms in~\eqref{eq:balance} exceed $a(d-r)$ and the remaining
term is at least $d$. Otherwise all $c-1$ terms are at least
$a(d-r)>d$. Now use $h\ge2$ and $|Z|=s-k+a-1$.
\end{remark}

\section{Vertex deletion and matching extension}\label{sec:tutte}

We use Theorem~\ref{th:cut} to determine when deleting at most $k$
vertices leaves a graph of even order without a perfect matching.
Write $o(H)$ for the number of odd components of $H$. The
Tutte--Berge formula~\cite{Berge} states that
\[
 |V(H)|-2\nu(H)=\max_{Y\subseteq V(H)}\bigl(o(H-Y)-|Y|\bigr).
\]
Indeed, every matching misses at least $o(H-Y)-|Y|$ vertices.
Let $g=|V(H)|-2\nu(H)$. If $g\le1$, equality holds for $Y=\varnothing$ by parity.
Otherwise adjoin $g-2$ new vertices, each adjacent to all others.
The resulting graph has even order and no perfect matching, since
such a matching would restrict to a matching of $H$ missing at most
$g-2$ vertices. By Tutte's theorem~\cite{Tutte} and parity, deleting
some set leaves at least two more odd components than the size of
the set. This set contains all the new vertices, since each is
universal. Its intersection $Y$ with $V(H)$ satisfies $o(H-Y)\ge|Y|+g$.

Choose an inclusion-maximal set $Y$ attaining the maximum.
Every component of $H-Y$ has odd order, and each non-singleton
component has minimum degree at least two. Indeed, adding a vertex of
an even component to $Y$ creates at least one new odd component.
Adding the neighbour of a leaf replaces one odd component by at least
two, including the isolated leaf. Both choices contradict maximality.
For a related criterion on matching extension, see~\cite{KMS}.

\begin{corollary}\label{cor:deletion}
Let $G$ be a primitive strongly regular graph of order $v$ and valency $k$.
If $D\subseteq V(G)$, $|D|\le k$ and $v-|D|$ is even, then $G-D$
has a perfect matching if and only if $D\ne N(x)$ for every vertex $x$.
\end{corollary}
\begin{proof}
Suppose $G-D$ has no perfect matching. Choose $Y$ as above for
$H=G-D$. Then $o(H-Y)\ge |Y|+2$. Put $S=D\cup Y$. By Theorem~\ref{th:cut},
\begin{equation}\label{eq:tutte}
 k+|Y|\ge |S|\ge k+c(G-S)-2\ge k+o(G-S)-2\ge k+|Y|.
\end{equation}
In particular $|D|=k$. Moreover every component is odd, ruling out
$3K_2$ in Theorem~\ref{th:cut}. Thus $2=c(G-S)=|Y|+2$ and $D=S=N(x)$.
Conversely, deleting $N(x)$ isolates $x$.
\end{proof}

Two applications of Corollary~\ref{cor:deletion} suffice to settle
both parts of the conjecture of Cioabă and Li.

\begin{proof}[Proof of Conjecture~\ref{conj:CL}]
Put $u=0$ if $v$ is even and $u=1$ otherwise, and let
$\ell=\lceil k/2\rceil-1$. Since $k$ is even when $u=1$, we have
$u+2\ell\le k-1\le v-3$. For every $u$-set $U$,
Corollary~\ref{cor:deletion} gives a perfect matching of $G-U$, hence
a matching of size $\ell$. For any such matching $M$, applying the
same corollary to $D=U\cup V(M)$ gives the required extension.
\end{proof}

\begin{corollary}\label{cor:local}
Let $G$ be a primitive strongly regular graph of even order $v$ and
even valency $k$. A matching $M$ of size $k/2$ extends to a perfect matching if
and only if $V(M)\ne N(x)$ for every $x$. In particular $G$ is
$k/2$-extendable if and only if no local graph $G[N(x)]$ has a perfect
matching.
\end{corollary}
\begin{proof}
Apply Corollary~\ref{cor:deletion} to $D=V(M)$. A perfect matching of
$G[N(x)]$ is precisely a matching with endpoint set $N(x)$.
\end{proof}

\begin{example}
The Shrikhande graph and the square lattice graph $L_2(4)$ have
the same parameters $(16,6,2,2)$. The local graph at any vertex of
the former is a $6$-cycle, whereas in the latter it is the disjoint
union of two triangles. By Corollary~\ref{cor:local}, only $L_2(4)$
is $3$-extendable. Cioabă and Li~\cite{CL} proved that
\[
 \operatorname{ext}(\text{Shrikhande graph})=2
 \qquad\text{and}\qquad
 \operatorname{ext}(L_2(4))=3.
\]
\end{example}

\section{Extendability of primitive strongly regular graphs}\label{sec:extension}
\begingroup
\addtolength{\abovedisplayskip}{-2.5pt}
\addtolength{\belowdisplayskip}{-2.5pt}
\addtolength{\belowdisplayshortskip}{-2pt}

Let $G$ be a primitive strongly regular graph with parameters
$(v,k,\lambda,\mu)$. A matching $M$ in $G-U$ extends to a perfect
matching of $G-U$ if and only if $G-D$ has a perfect matching,
where $D=U\cup V(M)$. We first allow $D$ to be arbitrary, treating
graphs with triangles in Section~\ref{sec:tri} and triangle-free graphs
in Section~\ref{sec:tf}. In Section~\ref{sec:proofs} we apply the resulting
criteria to matching extension.

Suppose $v-|D|$ is even and $G-D$ has no perfect matching. Choose
$Y$ as in Section~\ref{sec:tutte} for $H=G-D$. Put $S=D\cup Y$,
$s=|S|$ and $c=c(G-S)$. All components of $G-S$ are odd and each
non-singleton component has minimum degree at least two. Moreover,
\begin{equation}\label{eq:budget}
                  c\ge |Y|+2,\qquad s\le |D|+c-2.
\end{equation}

By the argument in Lemma~\ref{lem:radius}, if one component of $G-S$
has spectral radius greater than $r$, all others have spectral radius
less than $r$. Suppose some
component has order at least three and spectral radius at most $r$.
By averaging, its three smallest internal degrees have sum at most $3r$. The neighbourhoods
in $S$ of the corresponding vertices have pairwise intersection of
size at most $\max\{\lambda,\mu\}$. Consequently
\begin{equation}\label{eq:three}
                 s\ge 3k-3r-3\max\{\lambda,\mu\}.
\end{equation}

\subsection{Graphs containing triangles}\label{sec:tri}
Suppose $\lambda>0$ and put $f=k-2b$, where
$b=\max_{x\in V(G)}\nu(G[N(x)])$. Thus $f$ is the minimum number of
vertices left uncovered by a maximum matching of a local graph.
The next lemma gives the estimates needed to deal with $|D|>k$.

\begin{lemma}\label{lem:localdef}
We have $f\le k/(\lambda+1)$. If $f\ge3$, then $r$ and $h$ are
integers and
\[
 2\le\lambda\le r,\qquad h\ge\max\{3,\mu\},\qquad d-r\ge 2(f-1).
\]
\end{lemma}
\begin{proof}
Choose $x$ so that the $\lambda$-regular graph $J=G[N(x)]$ has $\nu(J)=b$.
The bound on $f$ is immediate for $f\le1$. If $f\ge2$, the
Tutte--Berge formula gives a set $W$ such that $J-W$ has $|W|+f$
odd components. At least $f$ of these have fewer than $\lambda$
edges to $W$, since there are at most $\lambda|W|$ such edges in
total. Each of these $f$ components has order at least $\lambda+1$,
since a component of order $j\le\lambda$ has at least
$j(\lambda-j+1)\ge\lambda$ edges to $W$. Thus $k\ge f(\lambda+1)$.

Suppose $f\ge3$. Then $\lambda\ge2$, since a $1$-regular graph
has a perfect matching. The restricted eigenvalues are integral by
\eqref{eq:conf}, as otherwise $\lambda+1=\mu=k/2$. Each of the $f$
components above has average degree greater than $\lambda-1$.
Interlacing applied to their union gives $r>\lambda-1$, so
$\lambda\le r$ and $\mu\le h$.

If $h=2$, then $k/(\lambda+1)=(2r+\mu)/(r+\mu-1)<3$.
Thus $h\ge3$. Finally $k\ge(\lambda+1)f$ gives
\[
 d-r=r(h-1)=\frac{r}{r+1}(k-\lambda-1)
   \ge \frac23(\lambda+1)(f-1)\ge 2(f-1).\qedhere
\]
\end{proof}

By Corollary~\ref{cor:deletion}, if $|D|\le k$ and $G-D$ has even
order, the only obstruction to a perfect matching of $G-D$ is an
isolated vertex. We next show that the same holds for a larger range
of values of $|D|$ whenever $f\ge3$.

\begin{proposition}\label{prop:robust}
Let $G$ be a primitive strongly regular graph with $\lambda>0$ and let
$D\subseteq V(G)$. If $v-|D|$ is even and $|D|\le k+\max\{0,f-2\}$, then $G-D$ has
no perfect matching if and only if it has an isolated vertex.
\end{proposition}
\begin{proof}
Suppose that $G-D$ has no perfect matching. By
Corollary~\ref{cor:deletion} we may assume that $f\ge3$.
Let $Y$ and $S$ be as in~\eqref{eq:budget}. Then
\begin{equation}\label{eq:posbudget}
                         s\le k+f+c-4 .
\end{equation}
Use the notation of Section~\ref{sec:vertex}. Choose a smallest
component $C$ of order $a$ and $x\in C$. The other $c-1$ components
$B_i$ lie in $L=L_x$. Put $z=|Z|=s-k+a-1$ and denote the order and
average degree of $G[B_i]$ by $b_i$ and $\bar d_i$, respectively.

\smallskip\noindent\textit{Case 1. $|C|>1$.}
Here $a\ge3$. If $c\ge f+1\ge4$, the estimate in
Remark~\ref{rem:quantitative} and $h\ge3$ give
\[
 s-k= z-a+1>2+\left(\frac{2(c-2)}3-1\right)a
             \ge2c-5,
\]
contrary to~\eqref{eq:posbudget}. Hence $c\le f$.
Thus $s\le k+2f-4$. Since $c\ge2$ and $a\ge3$, some component
has order at least three and spectral radius at most $r$.
By~\eqref{eq:three} it suffices to show that
$\Delta=2k-3r-3\max\{\lambda,\mu\}-2f+4>0$.
If $\mu\ge\lambda$, then $f\le k/3$ and $k=rh+\mu$ give
\[
 3\Delta\ge 4k-9r-9\mu+12=(4h-9)r-5\mu+12\ge 3h-6>0,
\]
since $\mu\le h$, $r\ge2$ and $h\ge3$. If $\lambda>\mu$, then
$f\le k/(\lambda+1)$, $r\ge\lambda$, $h\ge3$ and $\mu\ge1$ give
\[
 \Delta\ge\left(\frac{2h\lambda}{\lambda+1}-3\right)r
          +\frac{2\lambda\mu}{\lambda+1}-3\lambda+4
 \ge \frac4{\lambda+1}>0.
\]
Both cases are impossible.

\smallskip\noindent\textit{Case 2. $|C|=1$.}
In this case $C=\{x\}$. If $c=2$, then $Y=\varnothing$ by~\eqref{eq:budget},
so $x$ is isolated in $G-D$. Suppose $c\ge3$. Then
$z=s-k\le c+f-4$. We claim that
\begin{equation}\label{eq:psd}
                 z\ge \sum_{i=1}^{c-1} b_i\frac{d-\bar d_i}{h+\bar d_i}.
\end{equation}
Indeed, $Q=A(L)+hI$ is positive semidefinite by interlacing and
$Q\one=(d+h)\one$. Put $w=\one/(d+h)-\sum_i\one_{B_i}/(h+\bar d_i)$.
Since $\one_{B_i}^TQ\one_{B_i}=b_i(h+\bar d_i)$ and
$\one_{B_i}^TQ\one_{B_j}=0$ for $i\ne j$, we obtain
\[
 0\le w^TQw=\frac{|V(L)|}{d+h}-\sum_i\frac{b_i}{h+\bar d_i}.
\]
Substituting $|V(L)|=z+\sum_i b_i$ gives~\eqref{eq:psd}.

Since $\bar d_i\le d$, every summand in~\eqref{eq:psd} is non-negative.
At least $c-2$ indices satisfy $\bar d_i\le r$. For each of these, putting
$t=\bar d_i$ and using $b_i\ge1+t$, we obtain
\[
 b_i\frac{d-t}{h+t}\ge (1+t)\frac{d-t}{h+t}
       =r+\frac{t(d-r-1-t)}{h+t}\ge r,
\]
since $d-r=r(h-1)\ge2r$ and $r\ge2$. Hence $z\ge2(c-2)$.
A vertex of degree at most $r$ in one such $G[B_i]$ has at least
$d-r$ neighbours in $Z$, so $z\ge d-r\ge2(f-1)$.
Averaging gives $z\ge c+f-3$, a contradiction.
\end{proof}

\subsection{Triangle-free graphs}\label{sec:tf}

In this subsection we assume that $\lambda=0$ and $G\not\cong C_5$.
By~\eqref{eq:conf} the restricted eigenvalues are integral,
since otherwise $\lambda=\mu-1$ would force $\mu=1$ and $v=5$. We have
\begin{equation}\label{eq:tfpars}
 h=r+\mu,\qquad k=r^2+(r+1)\mu,\qquad v=1+k+k(k-1)/\mu .
\end{equation}
In particular $\mu=1$ forces $k$ odd and $v$ even. Applying the
average degree estimate of Section~\ref{sec:vertex} to an independent
set gives Hoffman's bound
\begin{equation}\label{eq:hoff}
 \alpha(G)\le \alpha_{\mathrm H}:=\frac{vh}{k+h}=\frac{(k-r)h}{\mu}
                =1+\frac{k(h-1)}{\mu}.
\end{equation}

When $r=1$, we shall need a sharper bound on $\alpha(G)$ for $\mu=2$
and a description of the independent sets attaining it.

\begin{lemma}\label{lem:smallone}
If $r=1$, then $\mu\in\{1,2\}$ and $\alpha(G)\le\mu+3$.
\end{lemma}
\begin{proof}
Here $k=2\mu+1$ and $v=6\mu+4$. Fix $x\in V(G)$. The graph
$L_x$ is $(\mu+1)$-regular of order $4\mu+2$. We claim that $L_x$
contains no $4$-cycle. Let $z,z'$ be distinct neighbours of $y$ in
$L_x$. Each has $\mu$ neighbours in the $(\mu+1)$-set
$N(x)\setminus N(y)$, by triangle-freeness. Thus $z,z'$ have at
least $\mu-1$ common neighbours there and one more, namely $y$, in
$L_x$. This accounts for all their common neighbours.

Counting vertices at distance at most two from $y$ in $L_x$ now
gives $4\mu+2\ge1+(\mu+1)^2$, so $\mu\le2$. For $\mu=1$,
\eqref{eq:hoff} gives $\alpha(G)\le4$. For $\mu=2$, the vertices
of $L_x$ correspond bijectively to the pairs of neighbours of $x$,
since each such pair has exactly one common neighbour other than $x$.
Adjacency corresponds to disjointness by triangle-freeness and
valency three in $L_x$. Thus $L_x\cong\Pett$. This description
determines $G$ up to isomorphism as the triangle-free Clebsch graph
with parameters $(16,5,0,2)$. An independent set $I$ containing $x$
gives a family of pairwise intersecting pairs on $N(x)$.
They either share a point or form a triangle, so there are at most
four pairs. Hence $\alpha(G)\le5$. If $|I|=5$, the four pairs share
a point $y\in N(x)$ and $I=N(y)$.
\end{proof}

We next describe the obstructions to a perfect matching after deleting
at most $2k-2$ vertices. Besides isolated vertices and pairs of leaves
with a common neighbour, there is one exceptional configuration
in the triangle-free Clebsch graph.

\begin{proposition}\label{prop:tf}
Let $G\not\cong C_5$ be a primitive triangle-free strongly regular
graph of valency $k$. Let $D\subseteq V(G)$ with $|D|\le2k-2$ and
suppose that $R=G-D$ has even order. Then $R$ has no perfect matching
if and only if at least one of the following holds.
\begin{enumerate}
\item $R$ has an isolated vertex.
\item Two vertices of degree one in $R$ have the same neighbour.
\item $G$ is the triangle-free Clebsch graph and
$V(R)=N[x]\cup\{y,z\}$ for some $x\in V(G)$ and $yz\in E(L_x)$.
\end{enumerate}
\end{proposition}
\begin{proof}
In (i) and (ii) the assertion is clear. In (iii), $R$ has order eight
and contains the independent set $N(x)$ of size five, so it has no
perfect matching. Since $y$ and $z$ have disjoint pairs of neighbours
in $N(x)$, $R$ has no isolated vertex and exactly one leaf.

Conversely, suppose that $R$ has no perfect matching and that
neither (i) nor (ii) holds. With the notation introduced at the
beginning of this section, \eqref{eq:budget} and~\eqref{eq:hoff} give
\begin{equation}\label{eq:tfs}
           s\le 2k+c-4,\qquad 2\le c\le \alpha(G)\le \alpha_{\mathrm H},
\end{equation}
since one vertex from each component gives an independent set.
If $c\le3$, then $|Y|\le c-2\le1$. Each singleton of $G-S$ must
have a neighbour in $Y$, and no two can have the same neighbour.
Thus at most $c-2$ components are singletons in this case.

\smallskip\noindent\textit{Case 1. $r=1$.}
By the minimum degree condition and interlacing, at least $c-1$
components are singletons. Hence $c\ge4$. The neighbourhoods of
three singletons give $s\ge3k-3\mu=3\mu+3$. Thus $G-S$ has at most
$3\mu+1\le7$ vertices by Lemma~\ref{lem:smallone}. A non-singleton
component would have odd order at least five by triangle-freeness
and minimum degree, leaving at least eight vertices in total.
Hence $G-S$ is independent and
\[
  2\mu+4=v-(2k-2)\le |V(R)|=c+|Y|\le2c-2\le2\mu+4.
\]
Thus $I=V(G-S)$ has size $\mu+3$ and $|Y|=\mu+1$. Since at most
$|Y|$ vertices of $I$ are leaves in $R$, at least two have degree
at least two. For $\mu=1$ these two vertices would have $|Y|=2$
common neighbours, a contradiction.

Hence $\mu=2$. By the proof of Lemma~\ref{lem:smallone}, $G$ is the
triangle-free Clebsch graph and $I=N(x)$ for some $x$. If $x\notin Y$,
each vertex of $Y$ has exactly two neighbours in $I$. This gives
only six edges between $I$ and $Y$, whereas the sum of the degrees
in $R$ of the vertices of $I$ is at least $|I|+2=7$. Hence $x\in Y$.
Write $Y=\{x,y,z\}$.
Since at most one vertex of $I$ has $x$ as its only neighbour in $R$,
the pairs $N(y)\cap I$ and $N(z)\cap I$ cover at least four vertices.
They are therefore disjoint, so $yz\in E(L_x)$, giving (iii).

\smallskip\noindent\textit{Case 2. $r\ge2$.}
At least $c-1$ components have spectral radius at most $r$.
For $r=2$ each such component is a singleton. Otherwise one of them
has spectral radius exactly two by the minimum degree condition.
By the argument of Lemma~\ref{lem:radius}, no other component has
larger spectral radius. The non-singleton component contains two
non-adjacent vertices, so $c<\alpha(G)\le \alpha_{\mathrm H}$. Applying the
average degree bound of Section~\ref{sec:vertex} to $G-S$ gives
\[
 s\ge\frac{(k-2)^2}{\mu}=2k+\alpha_{\mathrm H}-4,
\]
where $k=3\mu+4$ and $\alpha_{\mathrm H}=(k-2)(\mu+2)/\mu$.
This contradicts~\eqref{eq:tfs}.

For $r\ge3$ we have $k-3h=r(r-3)+(r-2)\mu>0$. If $c\le4$,
a non-singleton component of spectral radius at most $r$ would give
$s\ge3k-3h>2k$ by~\eqref{eq:three}, contrary to~\eqref{eq:tfs}.
Thus if $c\le4$, at least $c-1$ components are singletons.
This excludes $c\le3$. For $c=4$, three singletons give
$s\ge3k-3\mu>2k$, again a contradiction.

It remains to exclude $c\ge5$. Put $t=c-1$ and choose a vertex
of minimum internal degree in each of $t$ components of spectral
radius at most $r$. Each chosen vertex has at least $k-\rho$
neighbours in $S$, where $\rho=0$ for $r=2$ and $\rho=r$ for $r\ge3$.
Since $k=3\mu+4$ for $r=2$ and $k>3h$ for $r\ge3$, we have
\[
 k\ge 3\mu+2\rho+r+1\ge 3(\mu+\rho)+1.
\]

For each chosen vertex select $k-\rho$ neighbours in $S$. Let
$a_z$ count the selected sets containing $z\in S$. Any two sets
meet in at most $\mu$ vertices. Thus $\sum a_z=t(k-\rho)$ and
$\sum a_z^2\le t(k-\rho)+t(t-1)\mu$. By Cauchy--Schwarz and $s\le2k+t-3$,
\[
 Q(t):=t(k-\rho)^2-(2k+t-3)\bigl(k-\rho+(t-1)\mu\bigr)\le0.
\]
Using $(k-\rho)^2\ge k(k-2\rho)$ and $k-\rho+3\mu<2k$ to bound
$Q(4)$, and expanding $Q(t)-Q(4)$, we obtain
\begin{align*}
 Q(4)&\ge2k\bigl(k-3(\mu+\rho)\bigr)-(k-\rho+3\mu)>0,\\
 Q(t)-Q(4)&=(t-4)\bigl((k-\rho)^2-(k-\rho)-(2k+t)\mu\bigr).
\end{align*}
As $t\mu\le \alpha_{\mathrm H}\mu=(k-r)h<kh$, the second factor in the last line
exceeds $k(k-2\rho-1-2\mu-h)\ge0$, since $h=r+\mu$. Hence
$Q(t)\ge Q(4)>0$, a contradiction.
\end{proof}

\subsection{Proofs of Theorem~\ref*{th:exact} and Corollary~\ref*{th:CL}}\label{sec:proofs}

To determine $p_u(G)$, we apply Propositions~\ref{prop:robust}
and~\ref{prop:tf} to $D=U\cup V(M)$, where $|U|=u$ and $M$ is a
matching in $G-U$.

\begin{proof}[Proof of Theorem~\ref{th:exact}]
Let $(u,m)$ be admissible. If $u\ge k$, fix $x$ and choose a $u$-set $U$ containing
$N(x)$ but not $x$. Then $x$ is isolated in $G-U$, so $p_u(G)=0$ and
$G$ is not $(u,m)$-extendable.

Suppose $u<k$. By Theorem~\ref{th:cut} and Corollary~\ref{cor:deletion},
$G-U$ is connected and has a perfect matching for every $u$-set $U$.
Thus $G-U$ contains a matching of size $m$. If $m<p_u(G)$, every
such matching extends by definition. If $p_u(G)\le m$, then
$(u,p_u(G))$ is admissible and $G$ is not $(u,p_u(G))$-extendable.
By the monotonicity result of Liu and Yu~\cite{LiuYu,LiuYu2},
$G$ is not $(u,m)$-extendable either.

It remains to determine $p_u(G)$ for $u<k$.

\smallskip\noindent\textit{Case 1. $\lambda>0$.}
Put $p=\max\{\lceil(k-u)/2\rceil,k-u-b\}$ and recall that $f=k-2b$.
Let $|U|=u$ and let $M$ be a matching of size $m<p$ in $G-U$.
For $D=U\cup V(M)$, either $|D|\le k-1$ or
$|D|\le k+f-u-2$, according to which term gives the maximum.
If $M$ does not extend to a perfect matching of $G-U$, then $G-D$
has an isolated vertex $x$ by Proposition~\ref{prop:robust}.
At least $k-u$ neighbours of $x$ must be covered by $M$, and at most
$b$ edges can cover two such neighbours each. Hence
$k-u\le\min\{2m,m+b\}$, contrary to $m<p$.

Conversely, choose $x$ with $\nu(G[N(x)])=b$ and take
$j=\min\{b,\lfloor(k-u)/2\rfloor\}$ edges of a maximum matching in
$G[N(x)]$. Let $U$ consist of any $u$ neighbours of $x$ missed by
these edges. Match the remaining $k-u-2j\le\max\{1,f\}$ neighbours
greedily to distinct vertices of $L_x$. Each has $k-\lambda-1>0$
neighbours there. For $f\ge2$, Lemma~\ref{lem:localdef} gives
$k-\lambda-1\ge(\lambda+1)(f-1)\ge f$.
The resulting matching $M$ has size $k-u-j=p$ and leaves $x$
isolated in $G-U-V(M)$. Hence $p_u(G)=p$.

\smallskip\noindent\textit{Case 2. $\lambda=0$.}
If $G\cong C_5$, the only possible value of $u<k$ is $1$.
Deleting any vertex of $C_5$ leaves
a path on four vertices. Its unique perfect matching does not contain
the middle edge of the path. Hence $p_1(C_5)=1$.

Suppose now that $G\not\cong C_5$. If $u<\mu$, we can leave two
vertices with the same unique neighbour, as in Proposition~\ref{prop:tf}(ii).
Choose non-adjacent $x,y$ and put
$W=N(x)\cap N(y)$. Choose $U\subset W$ of size $u$ and
$w\in W\setminus U$. The sets $N(x)\setminus W$ and $N(y)\setminus W$
induce a $\mu$-regular bipartite graph. Indeed each vertex on the first
side is non-adjacent to $y$ and has no neighbour in $W$.
Match the two sides perfectly by Hall's theorem. Each vertex of
$W\setminus(U\cup\{w\})$ has $k-2$ neighbours outside
$N[x]\cup N[y]$. Since $k-2\ge\mu-1$, match these vertices greedily to
distinct such neighbours. This gives
a matching $M$ of size $k-\mu+\mu-u-1=k-u-1$. In $G-U-V(M)$,
both $x$ and $y$ have $w$ as their only neighbour. Hence $M$ does
not extend to a perfect matching of $G-U$, so $p_u(G)\le k-u-1$.
This construction generalises those in~\cite{CL} using a common neighbour of $x$ and $y$.

If $\mu\le u<k$, fix $x\in V(G)$ and choose a $u$-set
$U\subseteq N(x)$. Match the remaining $k-u$ neighbours greedily
to distinct vertices of $L_x$. Each has $k-1\ge k-u$ choices.
This isolates $x$ and gives $p_u(G)\le k-u$.

Conversely, let $U$ be any $u$-set and let $M$ be a matching of
size $m$ in $G-U$ which does not extend to a perfect matching of $G-U$.
Assume $m+u\le k-1$ and put $D=U\cup V(M)$. Then
$|D|\le2k-u-2$, so Proposition~\ref{prop:tf} applies. Since every
neighbourhood is independent, a vertex outside $D$ loses at most
$m+u$ neighbours. This excludes (i). In (ii) the two leaves $x,y$
each lose $k-1$ neighbours. Hence $m+u=k-1$, every edge of $M$
meets both neighbourhoods and $U\subseteq N(x)\cap N(y)$. The
common neighbour of $x,y$ in $G-D$ gives $\mu\ge u+1$. In (iii),
$k=5$ and $8=|D|\le8-u$, so $u=0$ and $m=4=k-1$.
Thus $u<\mu$ and $m=k-u-1$ in either case, proving both lower bounds.
\end{proof}

We now specialise the formula for $p_u(G)$ to $u=0$ and $u=1$.

\begin{proof}[\hypertarget{proof:CL}{Proof} of Corollary~\ref{th:CL}]
Let $G$ and $b$ be as in Theorem~\ref{th:exact}. If $v$ is even,
then $\operatorname{ext}(G)=p_0(G)-1$. Since $b\le\lfloor k/2\rfloor$,
we have $k-b\ge\lceil k/2\rceil$, and the first assertion follows
from~\eqref{eq:threshold} with $u=0$.

Suppose now that $v$ is odd. Then $k$ is even and
$\operatorname{nex}(G)=p_1(G)-1$. If $\lambda>0$, the result follows
from~\eqref{eq:threshold} with $u=1$. If $\lambda=0$ and
$G\not\cong C_5$, then $\mu\ge2$ by~\eqref{eq:tfpars}. Hence
$p_1(G)=k-2$. Finally, $p_1(C_5)=1$, so $\operatorname{nex}(C_5)=0$.
The lower bounds were proved directly in Section~\ref{sec:tutte}.
\end{proof}

\endgroup

\section{Some consequences of Theorem~\ref*{th:exact}}\label{sec:conseq}

We first describe the matchings of size $p_u(G)$ that fail to extend
when $\lambda=0$ and $u<\mu$. We then derive bounds from the local graphs
and treat the imprimitive case. Together these results answer a
question of Kutnar et al. for connected strongly regular graphs.

\subsection{Matchings of size \texorpdfstring{$k-u-1$}{k-u-1}}

Let $G\not\cong C_5$ be a primitive triangle-free strongly regular graph
and let $U\subseteq V(G)$ with $|U|=u<\mu$ and $v-u$ even.
Suppose that a matching $M$ of size $k-u-1$ in $G-U$ does not
extend to a perfect matching of $G-U$. Put $D=U\cup V(M)$.

In case (iii) of Proposition~\ref{prop:tf}, $G$ is the triangle-free
Clebsch graph and $U=\varnothing$. Since $V(M)=V(L_x)\setminus\{y,z\}$,
$M\cup\{yz\}$ is a perfect matching of $L_x\cong\Pett$. Conversely,
deleting any edge from a perfect matching of $L_x$ gives rise to
(iii). Cioabă and Li~\cite{CL} showed that no matching of size four
in $L_x$ extends to a perfect matching of $G$.

If (iii) does not hold, the proof of Theorem~\ref{th:exact} gives two
leaves $x,y$ with the same neighbour $w$ in $G-D$. Moreover, $U\subseteq N(x)\cap N(y)$ and every
edge of $M$ meets both neighbourhoods.
Since $G$ is triangle-free, every edge of $M$ with an end in
$N(x)\setminus N(y)$ has its other end in $N(y)\setminus N(x)$.
Each vertex of $(N(x)\cap N(y))\setminus(U\cup\{w\})$
is matched to a vertex outside $N[x]\cup N[y]$. Thus $M$ is of the
form described in the proof of Theorem~\ref{th:exact}.

For graphs of odd order we obtain the following consequence.

\begin{corollary}\label{cor:two}
Let $G\not\cong C_5$ be a primitive triangle-free strongly regular graph
of odd order and let $M$ be a matching of size $k-2$ in $G$. Then
the number of vertices $z\in V(G)\setminus V(M)$ for which $M$ does
not extend to a perfect matching of $G-z$ is either zero or two.
In the latter case, exactly two vertices of $G-V(M)$ have degree two.
They have the same neighbourhood in $G-V(M)$, consisting precisely
of the two vertices which cannot be missed.
\end{corollary}
\begin{proof}
We say that $z\in V(G)\setminus V(M)$ is \emph{forbidden} if $M$
does not extend to a perfect matching of $G-z$. Since $k$ is even,
we have $r\ge2$ by~\eqref{eq:tfpars}. Moreover, $\mu\ge2$.
If $z$ is forbidden, the preceding characterisation with $U=\{z\}$
gives $x,y$ with the same two remaining neighbours $z,w$.
Thus $w$ is forbidden as well. If three vertices had degree at most two
in $G-V(M)$, their neighbourhoods in $V(M)$ would give
\[
            2k-4\ge3(k-2)-3\mu,
\]
contradicting $k-3\mu=r^2+(r-2)\mu\ge4$. Hence each failure uses
the same two vertices $x,y$, and only $z,w$ are forbidden.
\end{proof}

\subsection{Local graphs}

Let $G$ be a primitive strongly regular graph. It follows from
Theorem~\ref{th:exact} that all the values of $p_u(G)$ can be
determined in polynomial time. Indeed, once the parameters of $G$
are known, it suffices to find a maximum matching in each of the $v$
local graphs of order $k$, using, for instance, the algorithm of
Edmonds~\cite{Edmonds}. The proof also gives, for each $u$, a set
$U$ of $u$ vertices and a matching of $G-U$ of cardinality $p_u(G)$
which does not extend to a perfect matching of $G-U$.

For $\lambda>0$ and $u<k$, one also obtains bounds using only the
parameters. By Lemma~\ref{lem:localdef} and Theorem~\ref{th:exact},
\[
 \left\lceil\frac{k-u}2\right\rceil\le p_u(G)\le
 \max\left\{\left\lceil\frac{k-u}2\right\rceil,
       \left\lfloor\frac{k(\lambda+2)}{2(\lambda+1)}\right\rfloor-u\right\}.
\]
For $u=0$, the lower and upper bounds are attained by the Shrikhande
graph and $L_2(4)$, respectively. Recall that these two graphs
have the same parameters.

If every local graph is the disjoint union of $t$ cliques of order
$a\ge2$, then $k=ta$, $\lambda=a-1$ and $b=t\lfloor a/2\rfloor$.
Thus $f=k-2b$ is zero for even $a$ and $k/(\lambda+1)$ for odd $a$.
It follows that the lower and upper bounds, respectively, are attained
for every $u<k$ with $v-u$ even.

For example, the point graph of a generalised quadrangle of order
$(s,t')$, with $s,t'\ge2$, has $t'+1$ lines through each point,
each contributing a clique of size $s$ in the neighbourhood. Distinct
such cliques are non-adjacent by the quadrangle axiom. Counting lines
and common neighbours gives parameters
$((s+1)(st'+1),s(t'+1),s-1,t'+1)$. For $(s,t')=(3,3)$ this gives
$k=12$, $b=4$ and extendability seven.

\subsection{Imprimitive strongly regular graphs}

We now determine which of the admissible pairs $(u,m)$ give
$(u,m)$-extendability when $G$ is imprimitive.

A disconnected strongly regular graph is a union of equal cliques.
For $u=0$ it satisfies all admissible extension requirements when the
clique size is even and none otherwise. For $1\le u\le v-2$, choose a
$u$-set containing one of two specified vertices in different cliques
and avoiding the other. Swapping the two changes the parity of the
remaining orders of both cliques. One deletion choice therefore leaves
an odd component and rules out every admissible $m$.

A connected imprimitive graph is complete multipartite with $t\ge2$
equal parts of size $a\ge2$. For $t=2$, all admissible pairs with
$u=0$ give $(u,m)$-extendability. If $u>0$, one can choose $U$ so
that the two parts of $G-U$ have different cardinalities, precluding
a perfect matching. For $t\ge3$ the exact condition is
\begin{equation}\label{eq:multipartite}
                         u+2m\le v-2a.
\end{equation}
For $u=0$ and $u=1$ this recovers the formulas of Cioabă and
Li~\cite{CL} for even and odd order, respectively. See also~\cite{KMS}
for $u=0$.
Indeed, a complete multipartite graph of even order has a perfect matching
precisely when no part exceeds half the order. For sufficiency, pair
vertices from the two largest parts repeatedly. Thus~\eqref{eq:multipartite}
suffices both for existence after deleting $U$ and for extension.
Conversely, let $n=v-u-2m<2a$ and fix a part $A$. We can choose
a matching of size $m$ leaving $\min\{a,v-2m\}$ vertices of $A$
uncovered. If $2m<v-a$, a maximum matching of $G-A$ misses at most
one vertex, so we may take $m$ of its edges.
Indeed, if $v-a$ is odd, then $t\ge4$ and deleting any one vertex
leaves at least $2a$ vertices, so the same criterion applies.
If $2m\ge v-a$, $G-A$ together with any $2m-v+a$ vertices of $A$ has a
perfect matching, since $m\ge(v-a)/2\ge a$. Now delete $u$ uncovered
vertices, taking those outside $A$ first. Of the $n$ vertices still
uncovered, $\min\{a,n\}>n/2$ lie in $A$, so the matching cannot extend.

\subsection{A question of Kutnar et al.}

For $u=0$, Theorem~\ref{th:exact} and the preceding classification
tell us when extendability first fails. We now ask whether this
failure can be witnessed by a matching covering the neighbourhood
of a vertex it misses.
Call a matching in $G-x$ covering $N(x)$ a neighbourhood obstruction
at $x$. Kutnar et al.~\cite{KMS} ask about co-edge-regular
graphs that are $\ell$-extendable but not $(\ell+1)$-extendable for
some $\ell\ge2$, with no neighbourhood obstruction of size at most
$\ell+1$. We answer their question for connected strongly regular
graphs of even order $v$, where $2\ell+4\le v$ so that both sizes
are admissible.

Among the primitive graphs, precisely the triangle-free graphs other
than the Petersen graph satisfy these conditions. Indeed, for $\lambda>0$ the construction for $u=0$
gives a matching $M$ of size $p_0(G)$ covering $N(x)$ for some
$x\notin V(M)$. If $\lambda=0$,
every neighbourhood obstruction has at least $k$ edges, whereas
$p_0(G)=k-1$. The restriction $\ell\ge2$ excludes
$k=3$, which gives the Petersen graph.

Every matching of $K_{a,a}$ extends to a perfect matching.
For $t\ge3$ equal parts of size $a$, \eqref{eq:multipartite} gives
$\ell=(t-2)a/2$. A neighbourhood obstruction needs at least
$\lceil(t-1)a/2\rceil$ edges, greater than $\ell+1$ exactly when
$a>2$. When $a=2$, a perfect matching on the other parts realises the
bound. Hence the additional connected examples have $t\ge3$, $a\ge3$
and $ta$ even. In particular for $\ell=3$ the connected strongly
regular examples are the triangle-free Clebsch graph, $K_{6,6,6}$
and $K_{3,3,3,3}$. Indeed the primitive triangle-free parameters at $k=5$ are
$(16,5,0,2)$ by~\eqref{eq:tfpars}. These determine the graph by the
description of $L_x$ in the proof of Lemma~\ref{lem:smallone}.

The following example exhibits two matchings of size $p_0(G)$
that fail to extend, only one of which is a neighbourhood obstruction.

\begin{example}
Let $G=\overline{L_2(4)}$. Label the vertices of $G$ by the cells
$ij$, $0\le i,j\le3$, of a $4\times4$ array. Two cells are adjacent in $G$ if and only
if they differ in both coordinates. Thus $G$ is a primitive strongly
regular graph with parameters $(16,9,4,6)$. The matching
\[
 \{11\,{-}\,22,\ 12\,{-}\,33,\ 13\,{-}\,21,\ 23\,{-}\,31,\ 32\,{-}\,10\}
\]
covers $N(00)$, with its first four edges in $G[N(00)]$.
Thus $b=4$ and $p_0(G)=5$ by Theorem~\ref{th:exact}.

On the other hand, consider the matching
\[
 M=\{12\,{-}\,20,\ 13\,{-}\,30,\ 21\,{-}\,32,\ 22\,{-}\,33,\ 23\,{-}\,31\}.
\]
The vertices of $G-V(M)$ are the four cells of row $0$ and the
two cells $10,11$.
All six have positive degree in the remaining graph, so $M$ does not
cover the neighbourhood of any vertex outside its support. Yet the four
vertices in row $0$ are independent and have only two possible partners.
Consequently, $M$ cannot be extended to a perfect matching of $G$.
\end{example}

\section{Simultaneous vertex and edge cuts}\label{sec:mixed}

Allowing mixed cuts preserves the scattering number. Indeed, for
every connected non-complete graph $X$,
\[
 \max_{\substack{S\subseteq V(X),\ B\subseteq E(X-S)\\
 q=c(X-S-B)\ge2}}(q-|S|-|B|)=\scat(X).
\]
Put $s=|S|$, $c=c(X-S)$ and $\kappa=\kappa(X)$.
If $c\ge2$, then $q\le c+|B|$ suffices. If $c=1$, the first
disconnection requires at least $\max\{1,\kappa-s\}$ edge deletions,
since the edge connectivity of $X-S$ is at least its vertex
connectivity. Each subsequent deletion adds at most one component.
Thus $|B|\ge\max\{1,\kappa-s\}+q-2$, whence
\[
 q-s-|B|\le2-\kappa\le\scat(X).
\]
Taking $B=\varnothing$ gives the reverse inequality.
For background on mixed connectivity, see Berg and Jordán~\cite{BJ}.

\medskip
By Theorem~\ref{th:cut}, this maximum is $2-k$ for a primitive
strongly regular graph of valency $k$.

To determine the extremal pairs $(S,B)$, we use the following lemma.
For $S=\varnothing$ it follows from Brouwer and
Haemers~\cite{BH}. In fact, a cut with both sides of
order at least two then has at least $2k-2$ edges
by Cioabă, Koolen and Li~\cite{Dis}.

\begin{lemma}\label{lem:shores}
Let $G\not\cong C_5$ be a primitive strongly regular graph of order $v$ and
valency $k$. Let $S\subseteq V(G)$ have size $s<k$ and put $p=k-s$.
Every edge cut of $G-S$ has size at least $p$, and every edge cut of
size $p$ has a side consisting of a single vertex.
\end{lemma}
\begin{proof}
The minimum degree of $G-S$ is at least $p$, so it suffices to
exclude a cut of size $t\le p$ with both sides $U,W$ of order at
least two. The connected complement of $G$ has valency at least
three, since the only primitive cycle is $C_5$. Thus
\[
 t\le p\le v-s-4=(|U|-2)+(|W|-2).
\]
Adapting an argument of Cheng, Lipman and Lipták~\cite{CLL}, select the endpoint
in $U$ of each of the first $\min\{t,|U|-2\}$ crossing edges and
the endpoint in $W$ of each remaining edge. Repeated endpoints only
reduce the number of vertices selected. Deleting these vertices
together with $S$ leaves at least two vertices on each side and
no edges between the sides. Yet by Theorem~\ref{th:cut}
a vertex cut of size at most $k$ leaves exactly two components,
one of them a singleton. This is impossible.
\end{proof}

For the triangular graphs $T(n)$, $n\ge5$, the description of
mixed cuts of total size $k$ also follows from Ning, Li and Zhang~\cite{NLZ}.

\begin{theorem}\label{th:mixed}
Let $G$ be a primitive strongly regular graph of valency $k$.
For $S\subseteq V(G)$ and $B\subseteq E(G-S)$ write $H=G-S-B$.
If $q=c(H)\ge2$, then
\begin{equation}\label{eq:mixed}
                       |S|+|B|\ge k+q-2 .
\end{equation}
For $G\not\cong C_5$, equality holds precisely in the following cases.
\begin{enumerate}
\item There is a vertex $x$ with $S\subseteq N(x)$ and
$B=\{xu:u\in N(x)\setminus S\}$. In this case $q=2$.
\item $G\cong\Pett$, $G-S\cong3K_2$, and $B$ is any subset of the
three remaining edges. In this case $q=3+|B|$.
\end{enumerate}
For $G\cong C_5$ and $q\ge2$, equality holds if and only if $S$ is independent.
\end{theorem}

\begin{proof}
The general observation and Theorem~\ref{th:cut} give~\eqref{eq:mixed}.
Set $s=|S|$ and $c=c(G-S)$. If $G\cong C_5$, then $H$ is a forest
since $q\ge2$. The number of edges of $G-S$ is $5-2s+|E(G[S])|$, so
$q=s+|B|-|E(G[S])|$, as required.

Suppose $G\not\cong C_5$. If $c\ge2$, equality requires both equality in
Theorem~\ref{th:cut} and $q=c+|B|$. In the neighbourhood case $G-S$
consists of an isolated vertex and $L_x$. The latter has no bridges
by Lemma~\ref{lem:local}, so $B=\varnothing$. In the Petersen case each edge
of $3K_2$ is a bridge, and every choice of $B$ gives equality.

Now let $c=1$ and suppose equality holds. The bound on $|B|$ above
forces $s<k$. Put $p=k-s$. If the first disconnection occurs at
step $j$ in any ordering of $B$, then $p\le j\le |B|-q+2=p$.
Thus every $p$-subset of
$B$ disconnects $G-S$. By Lemma~\ref{lem:shores} it consists of
all edges at some vertex $x$ of $G-S$, and $S\subseteq N(x)$.

If $|B|>p$, take two such subsets with $p-1$ common edges. Their
centres $x,y$ are distinct and $S\subseteq N(x)\cap N(y)$. The only
possible common edge is $xy$, so
\[
 k-1=s+p-1\le\max\{\lambda+1,\mu\}\le k-2,
\]
since $k-\lambda-1=(r+1)(h-1)\ge2$ and $k-\mu=rh\ge2$.
Hence $|B|=p$ and $q=2$.

Conversely, in (i) we have $|S|+|B|=k$ and $x$ is isolated, so
\eqref{eq:mixed} forces $q=2$. The converse in (ii) was verified above.
\end{proof}

\section{Strong matching preclusion and forbidden edges}\label{sec:applications}

We now apply Theorem~\ref{th:mixed} to prove Theorem~\ref{th:failure}.

\begin{proof}[Proof of Theorem~\ref{th:failure}]
Let $H=G-D-B$ and let $\epsilon\in\{0,1\}$ be the parity of $|V(H)|$.
If $H$ has no matching missing exactly $\epsilon$ vertices, then
$|V(H)|-2\nu(H)\ge2+\epsilon$. By the Tutte--Berge formula, some
$Y\subseteq V(H)$ satisfies $o(H-Y)\ge|Y|+2+\epsilon$.

Put $S=D\cup Y$, $B'=B\cap E(G-S)$ and $q=c(H-Y)$. Since
$H-Y=G-S-B'$, Theorem~\ref{th:mixed} gives
\[
 k+|Y|\ \ge\ |S|+|B'|\ \ge\ k+q-2\ \ge\ k+|Y|+\epsilon .
\]
Hence $\epsilon=0$ and equality holds throughout. In particular,
$|D|+|B|=k$ and $B'=B$. Since
$|Y|+2\le o(H-Y)\le c(H-Y)=|Y|+2$, every component of $H-Y$ has
odd order.

If $G\cong C_5$, then $|V(H)|$ even and $|D|+|B|=2$ imply
$|D|=|B|=1$. Deleting one vertex leaves a path on four vertices.
Deleting a further edge prevents a perfect matching exactly when the
edge is an end edge, isolating a vertex.

For $G\not\cong C_5$, case (i) of Theorem~\ref{th:mixed} gives $q=2$ and
$Y=\varnothing$, so $H$ has an isolated vertex. In case (ii) all three
edges of $G-S$ must be deleted, since any remaining edge would give
an even component. Hence $B$ is an induced matching of size three in
$\Pett$. Here $q=6$, so $|Y|=4=|S|$ and $D=\varnothing$.

Conversely, an isolated vertex prevents a perfect matching. If $B$ is
an induced matching of size three in the Petersen graph, its six
endpoints are independent after deleting $B$. They cannot all be matched
to the four other vertices. In the isolation case the $k$ incident
edges require at least $k$ deletions, and in the Petersen case $|B|=k$.
\end{proof}

\subsection{Minimum strong matching preclusion sets}
The strong matching preclusion number $\smp(G)$ is the least total
number of vertices and edges whose deletion leaves a graph with
neither a perfect nor a near-perfect matching~\cite{PI}.
A minimum set contains no edge incident with a deleted vertex, since
such an edge could be omitted. Thus we can count minimum sets as
pairs $(D,B)$ with $B\subseteq E(G-D)$.

\begin{corollary}\label{cor:count}
Let $G$ be a primitive strongly regular graph of order $v$ and
valency $k$. Then $\smp(G)=k$. Moreover, $G$ has exactly $v\,2^{k-1}$
minimum strong matching preclusion sets, unless $G$ is the Petersen
graph, in which case it has exactly $45$.
\end{corollary}
\begin{proof}
Theorem~\ref{th:failure} gives the lower bound. For the standard
isolation construction~\cite{PI}, choose
$x\in V(G)$, take any $D\subseteq N(x)$ with $|D|\equiv v\pmod2$,
and delete all remaining edges incident with $x$. This isolates $x$ in
a graph of even order. Conversely, every isolation in an even-order graph obtained by $k$
deletions has this form. There are $2^{k-1}$ choices for $D$ per vertex.
By~\eqref{eq:mixed} the residual graph has exactly two components and,
since $v-k\ge3$, only one of them can be an isolated vertex.
Thus no set is counted twice.

The only other possibility is an induced matching of size three in
$\Pett$. For the induced matchings of this graph, see also
Skupień~\cite{Sk}. Each edge $uv$ lies in exactly one such matching. The four
vertices outside $N[u]\cup N[v]$ induce $2K_2$, as shown at the end of
the proof of Theorem~\ref{th:cut}. Hence the $15$ edges of $\Pett$
give $15/3=5$ additional sets. Thus $\Pett$ has
$10\cdot 2^2+5=45$ minimum strong matching preclusion sets.
\end{proof}

If only edges may be deleted, we obtain the \emph{matching preclusion
number} $\mpn(G)$. In particular, $\mpn(H)=0$ if $H$ has even order
and no perfect matching. For $0\le u\le k$ with $v-u$ even,
Theorem~\ref{th:failure} gives
\[
             \min_{|U|=u}\mpn(G-U)=k-u.
\]
Deleting fewer than $k-u$ edges from $G-U$ leaves a perfect matching.
For equality, delete $u$ neighbours of $x$ and all remaining edges
at $x$. If $u=k$, deleting $N(x)$ alone suffices. We return to
$\mpn(G)$ for graphs of odd order in Section~\ref{sec:odd}.

\subsection{Prescribed and forbidden matchings}
Porteous and Aldred~\cite{PA} introduced the property $E(m,n)$.
For a connected graph of even order $v\ge2(m+n+1)$ with a perfect
matching, it requires that for every pair of edge-disjoint matchings
$M,F$ of sizes $m,n$ there be a perfect matching containing $M$ and
avoiding $F$. Note that $M$ and $F$ may have common endpoints.
Cioabă, Koolen and Li~\cite{CKL} suggested the study of
this property for distance-regular graphs.

Theorem~\ref{th:failure} also allows us to prescribe a set $U$ of vertices
to be missed by the matching. This set must be disjoint from $V(M)$
but may meet $V(F)$.

\begin{corollary}\label{cor:forbidden}
Let $G$ be a primitive strongly regular graph of order $v$ and valency $k$.
Let $M,F$ be edge-disjoint matchings of sizes $m,n$. Let
$U\subseteq V(G)\setminus V(M)$ be any set with $v-|U|$ even.
Set $D=V(M)\cup U$. Suppose
\[
                          2m+n+|U|\le k .
\]
There is a matching containing $M$, avoiding $F$, and covering precisely
$V(G)\setminus U$, except in the following cases, all of which require
equality in the displayed bound.
\begin{enumerate}
\item $n=0$ and $D=N(x)$ for some $x$.
\item $n=1$, $F=\{xy\}$ and, after possibly interchanging $x$ and $y$,
$D=N(x)\setminus\{y\}$.
\item $G\cong\Pett$, $M=U=\varnothing$, and $F$ is an induced matching of
size three.
\end{enumerate}
In each listed case the required matching does not exist.
\end{corollary}
\begin{proof}
The desired extension exists precisely when $G-D-B$ has a perfect
matching, where $B=F\cap E(G-D)$. This graph has even order.
By Theorem~\ref{th:failure}, failure forces $|D|+|B|=k$, hence $B=F$.
If a vertex $x$ is isolated, every edge of $F$ is incident with $x$
and every vertex of $D$ is a neighbour of $x$. Since $F$ is a matching,
this gives exactly (i) and (ii). The other obstruction in
Theorem~\ref{th:failure} gives (iii). The converse in each case follows
from the same theorem.
\end{proof}

In particular, subject to the order condition, every even-order primitive
strongly regular graph has $E(m,n)$ when $2m+n<k$. For $2m+n=k$
and $n\ge2$, the only exception is the Petersen graph with $(m,n)=(0,3)$.

For claw-free graphs the strict range $2m+n<\kappa(G)$ was established
by Aldred et al.~\cite{AHPP} (see also~\cite{PA}).
This covers, in particular, the even-order triangular and square lattice
graphs in the stated order range. Corollary~\ref{cor:forbidden} includes
the boundary and applies also when claws are present.

\section{Ordinary matching preclusion for graphs of odd order}\label{sec:odd}
If $G$ has even order, Theorem~\ref{th:failure} with $D=\varnothing$
gives $\mpn(G)=k$ and characterises all the minimum matching
preclusion sets of $G$. Suppose now that $G$ has odd order. A
near-perfect matching may miss an isolated vertex. Hence a natural
way of obtaining a graph without a near-perfect matching is to isolate
two vertices.

For $x\in V(G)$, let $E_x$ denote the set of edges incident with $x$.
If $xy\in E(G)$, then $E_x\cup E_y$ gives the bound $\mpn(G)\le2k-1$,
a special case of a result of Wang et al.~\cite{WMCZ}.

\begin{theorem}\label{th:odd}
Let $G$ be a primitive strongly regular graph of odd order $v$ and
valency $k$.
\begin{enumerate}
\item If $G\not\cong L_2(3)$, then $\mpn(G)=2k-1$. The minimum sets are
precisely the $vk/2$ sets $E_x\cup E_y$ with $xy\in E(G)$.
\item If $G\cong L_2(3)$, then $\mpn(G)=6$. The minimum sets are precisely
the six sets $E(G-Y)$ with $Y$ an independent triple.
\end{enumerate}
\end{theorem}

The numerical value in (ii) was obtained by Hu et al.~\cite{Hu}
for the ternary $2$-cube $Q_2^3=C_3\square C_3$. The value for
odd cycles is also known~\cite{WMCZ}.

For $C_5$ the full assertion follows directly. Deleting any two edges
leaves two paths, possibly including a singleton, of opposite parity.
Of the three-edge deletions, precisely those leaving two incident edges
destroy all matchings of size two. These are the five sets in (i).

In the remainder of this section we may therefore assume that
$G\not\cong C_5$. Since $G$ is regular and has odd order, both
$k$ and the complementary valency $v-1-k$ are even and at least four.
Indeed a connected $2$-regular graph of diameter two and odd order
is $C_5$. Recall the notation of Section~\ref{sec:vertex}.

If $k=4$, the irrational case is impossible since $r(r+1)=2$.
Thus $r=1$ because $rh<4$, and $\lambda=\mu+1-h\ge0$ forces $h=2$.
The parameters are $(9,4,1,2)$. Every edge belongs to one triangle
and each vertex to two triangles. The graph on the six triangles, with
two adjacent if they meet, is simple and cubic. It is triangle-free,
since three pairwise intersecting triangles would determine an extra
triangle on their three points of intersection. It is therefore $K_{3,3}$
(the three neighbours of any vertex form an independent set).
Thus $G$ is its line graph $L_2(3)$.

Suppose $k\ge6$. The complement also has valency at least six,
since valency four would give $v=9$ and $k=4$. Moreover $d\ge3$, as $d=2$
would give $r=1$, $h=2$ and $v-1-k=2k/(k-2)\le3$. Finally
$r\le k/2-1\le k-4$, by integrality and $2r\le d<k$ in the
integral case, and by $k=2r(r+1)$ otherwise.

For a matching preclusion set $B$, the Tutte--Berge formula gives
a set $Y$ with $o((G-B)-Y)\ge |Y|+3$. We first bound the number
of edges of $G$ leaving each non-trivial component of $(G-B)-Y$.

\begin{lemma}\label{boundary}
If $U\subseteq V(G)$ and $2\le |U|\le v-2$, then $|\partial U|\ge2k-2$. For $k\ge6$ equality requires that one
side consist of two adjacent vertices.
\end{lemma}
\begin{proof}
The assertion follows from a result of Cioabă, Koolen and Li~\cite{Dis}.
For completeness, we give a proof for graphs of odd order.
Let $a<v/2$ be the order of the smaller side.
The elementary bound $a(k-a+1)$ gives the assertion for $a=2$
and is strict for $2<a<k-1$. For $a\ge k-1$, applying the Laplacian
to the centred indicator of this side gives
\[
 |\partial U|\ge (k-r)a(v-a)/v>(k-r)a/2.
\]
For $k\ge6$ the last expression is at least $2(k-1)$.
For $k=4$ it is at least $9/2$, and the boundary has even size.
\end{proof}

When all components are singletons, we shall need a lower bound
on the number of edges induced by $Y$.

\begin{lemma}\label{sparse}
If $k\ge6$, every set $Y$ of $(v-3)/2$ vertices induces at least
$k/2$ edges.
\end{lemma}
\begin{proof}
Put $e(Y)=|E(G[Y])|$ and suppose $2e(Y)\le k-2$. For any $x\in Y$,
let $j$ be its degree in $G[Y]$ and put $Z=Y\setminus N[x]$.
Comparing the degree sums of $Z$ and its complement in the
$d$-regular graph $L_x$ gives
\[
 \begin{aligned}
 k-2\ge2e(Y)&\ge2j+2e(Z)\ge2j+d(2|Z|-|V(L_x)|)\\
             &= k-4+(d-1)(k-4-2j).
 \end{aligned}
\]
As $d\ge3$, the even integer $k-4-2j$ cannot be positive.
Thus every vertex of $G[Y]$ has degree at least $(k-4)/2$.
Since $v-1-k\ge6$, we have $|Y|\ge(k+4)/2$, giving
$2e(Y)\ge(k^2-16)/4>k-2$ for $k\ge6$, a contradiction.
\end{proof}

It remains to combine the two preceding lemmas with the Tutte--Berge formula.

\begin{proof}[Proof of Theorem~\ref{th:odd}]
Let $B$ be a minimum matching preclusion set of $G$ and put $H=G-B$.
We have $|B|\le2k-1$. If $G\cong L_2(3)$, then $|B|\le6$.
Indeed, for any independent triple $I$, the graph $G-I$ has
$18-3\cdot4=6$ edges. Deleting these edges makes the six vertices
outside $I$ independent, so a matching has at most three edges.

Since $H$ has odd order and no near-perfect matching, the
Tutte--Berge formula gives $Y\subseteq V(H)$ with
$o(H-Y)\ge |Y|+3$. Let $C_1,\ldots,C_q$ be all the components
of $H-Y$, of which $t$ have order greater than one. In $G$ every
edge between two components belongs to $B$ and is counted twice
in the sum of their boundaries. Edges to $Y$ contribute
$k|Y|-2e(Y)$. As $q\ge3$, each component has at least two vertices
on the other side of its cut. By Lemma~\ref{boundary},
\[
 kq+t(k-2)\le\sum_i|\partial C_i|\le2|B|+k|Y|-2e(Y).
\]
Since $2|B|<4k$, we have $q\le |Y|+3$. Thus $q=o(H-Y)=|Y|+3$.
All components are odd and
\begin{equation}\label{oddbudget}
 3k+t(k-2)+2e(Y)\le2|B|.
\end{equation}

For $k=4$, the bound $|B|\le6$ in \eqref{oddbudget} forces $|B|=6$,
$t=0$ and $e(Y)=0$. Thus $9=2|Y|+3$ and $B=E(G-Y)$.
Independent triples are exactly the six ways of choosing one cell
in each row and column. The six edge sets are distinct, since every
vertex outside $Y$ has at least one neighbour outside $Y$.

Now let $k\ge6$. If $t=0$, then $|Y|=(v-3)/2$ and
\eqref{oddbudget} gives $2e(Y)\le k-2$, contrary to Lemma~\ref{sparse}.
Consequently,
\[
 4k-2\le3k+t(k-2)+2e(Y)\le2|B|\le4k-2.
\]
Thus $t=1$, $|B|=2k-1$ and the unique non-trivial component has
edge boundary of size $2k-2$. By Lemma~\ref{boundary} one side of its cut
consists of two adjacent vertices $x,y$. Since the component has odd order, these lie outside it. There
are already at least two other odd components. Thus $Y=\varnothing$
and $x,y$ are isolated in $H$. This gives $B=E_x\cup E_y$.
Conversely, for each edge $xy$ the deletion of $E_x\cup E_y$ isolates
precisely $x$ and $y$. Thus distinct edges give distinct minimum
matching preclusion sets.
\end{proof}

\section{Concluding remarks}\label{sec:scope}

The hypothesis that $G$ is primitive cannot be dropped from
Theorems~\ref{th:cut} and~\ref{th:failure}. For instance, in $K_{4,4}$
the deletion of one part
leaves four isolated vertices, violating~\eqref{eq:cut}. Deleting two
vertices from the same part leaves $K_{2,4}$, which has no perfect
matching despite the deletion of fewer than $k$ vertices.

\subsection{Vertex cuts and toughness}

For primitive strongly regular graphs one may also ask how small a
vertex cut can be if no component is a singleton. Under the assumptions
$k\ge3$ and $\lambda<k/2$, Zhang and Li~\cite{ZL}
give the bound $|S|\ge 2k-\lambda-3$ for such cuts. Combining their
result with Remark~\ref{rem:quantitative}, for $k\ge3$, $\lambda<k/2$,
$c\ge4$ and smallest component order $a\ge2$, we obtain
\[
 |S|\ge\max\left\{2k-\lambda-3,\,
 k+c-1+\left\lfloor\frac{(c-4)(a-2)}{2}\right\rfloor\right\}.
\]
By Zhang and Li~\cite{ZL}, the first term can be replaced by
$2k-\lambda-2$ if $\mu\le k/2$. The same improvement holds if $a\ne3$.
Indeed, a component of order two already has $2k-\lambda-2$ external
neighbours. For $a\ge4$, equality at $2k-\lambda-3$ is excluded
by the same theorem of Zhang and Li, since it requires the external
neighbourhood of an induced three-vertex path, which would then
be a component. Note that the assumption $a\ge2$ excludes the cuts
occurring in~\eqref{eq:tutte}, since in that case $G-S$ always has
an isolated vertex.

The toughness $t(G)$ is the minimum of $|S|/c(G-S)$ over vertex cuts.
The bound of Greaves and Zhu~\cite{GZ} gives
$t(G)\ge(k-r)/h$. Even exact toughness together with connectivity need
not give~\eqref{eq:cut} by the two inequalities $s\ge c\,t(G)$ and
$s\ge\kappa(G)$ alone. For instance, the Kneser graph $KG(8,2)$ on
the pairs of an eight-element set, adjacent when disjoint, has valency
$15$ and toughness $3$ by Cioabă and Wong~\cite{CW}. For $c=4$,
the two bounds therefore give only
$s\ge15$. By Theorem~\ref{th:cut}, $s\ge17$, and equality is
impossible since $c=4$. Hence $s\ge18$.
In fact, $s=24$. Suppose one component contains two disjoint pairs.
Every vertex in the other three components is non-adjacent to both,
so it must contain one point from each pair. The four possible pairs
induce $2K_2$, whose induced subgraphs have at most two components.
Thus all four components are singletons, as happens when we retain
four pairs through a fixed point.

A graph is $p$-factor-critical if deleting any $p$ vertices leaves
a perfect matching. For $p=k-1$, the numerical hypotheses of Lu and
Yu~\cite{LY} would require $15>12(1+\varepsilon)/\varepsilon$ and
$t(G)\ge1+\varepsilon$, forcing $\varepsilon>4$ and hence $t(G)>5$.

\subsection{Matching preclusion}

When $D=\varnothing$ and $v$ is odd, Theorem~\ref{th:failure} also
follows from Theorem~\ref{th:odd}. For $v$ even, we show how the
case $D=\varnothing$ can be deduced from earlier results.
Brouwer and Haemers~\cite{BH} proved that $G$ is $k$-edge-connected
and that, for $k\ge3$, every edge cut of size $k$ isolates a vertex.
By a theorem of Plesník~\cite{Pl}, deleting at most $k-1$ edges
leaves a graph with a perfect matching. Since $k\ge3$, a criterion
of Cheng, Lipman and Lipták~\cite{CLL} (see also~\cite{LW}) implies
that every set of $k$ edges destroying all perfect matchings isolates
a vertex, provided $\alpha(G)<(v-2)/2$.

To check this hypothesis, take a maximum independent set $I$ and
$x\in I$. Then $I\setminus\{x\}$ is independent in the $d$-regular
graph $L_x$. Counting its incident edges gives
\[
  2(\alpha(G)-1)\le |V(L_x)|=v-k-1.
\]
Thus $\alpha(G)<(v-2)/2$ for $k\ge4$. For $k=3$, the inequalities
$k-\mu\ge2$ and $k-\lambda-1\ge2$ give $\mu=1$ and $\lambda=0$.
This is the Petersen graph, treated by Park and Ihm~\cite{PI}.

\subsection{Strong matching preclusion}

For a primitive strongly regular graph $G$ of valency $k$, the isolation
construction in Section~\ref{sec:applications} gives $\smp(G)\le k$.
A sufficient condition for equality is that $G$ remain Hamiltonian
after any set of at most $k-2$ vertex and edge deletions.
This assertion for $\smp$ appears in Bonneville, Cheng and
Renzi~\cite{BCR} for regular graphs of even order and in
Mao et al.~\cite{MWCM} for graphs of either parity.

Indeed, deleting one more vertex or edge leaves a spanning path and
hence a perfect or near-perfect matching. The Petersen graph fails the
Hamiltonicity condition. The additional conclusion $\mpn(G)=k$
in~\cite{MWCM} need not hold for graphs of odd order. Indeed, $C_5$ satisfies
the condition, whereas $\mpn(C_5)=3$ by Theorem~\ref{th:odd}.

Since $\overline G$ is also primitive strongly regular, it follows from
Corollary~\ref{cor:count} that
\[
             \smp(G)+\smp(\overline G)=v-1,
\]
attaining the upper bound of Mao et al.~\cite{MWCM}.

Lin and Lin~\cite{LL} proved that $\smp(FQ_n)=n+1$ for even $n\ge4$
and suggested studying the minimum strong matching preclusion sets of
these graphs.
The folded $4$-cube is the Cayley graph on $\mathbb F_2^4$ with the
four unit vectors and their sum as generators. The ten sums of
unordered pairs of distinct generators are precisely the non-zero non-generators,
so its parameters are $(16,5,0,2)$. Theorem~\ref{th:failure} gives a complete
description for $n=4$. All minimum sets isolate a vertex,
and their numbers for $0$, $2$ and $4$ deleted vertices are respectively
$16$, $160$ and $80$.

\end{document}